\documentclass[12pt]{article}
\usepackage{times}
\usepackage{amsmath,amssymb}
\usepackage{theoremref}
\usepackage[utf8]{inputenc}
\usepackage{indentfirst,hyperref}
\usepackage{graphicx,tikz}
\usepackage{xcolor}
\usepackage{xskak}
\usepackage[T1]{fontenc}
\usepackage{amsthm}
\usepackage{indentfirst}

\usepackage{parskip}
\newtheorem{problem}{Question}%[section]

\newtheorem{theorem}[problem]{Theorem}

\newtheorem{lemma}[problem]{Lemma}

\newtheorem{corollary}[problem]{Corollary}
\newtheorem{question}[problem]{Question}

\title{On Two Questions of Gray and Johnson}
\author{Kada Williams}

\begin{document}

\maketitle

\begin{abstract}
Inspired by the isoperimetric problem and dispersion modelling, Gray and Johnson studied random walks a in $d$-regular graph partitioned into equal parts $R$ and $B$. They characterised the possible values of the two probabilities that a $t$-step random walk stays in $R$ and $B$, respectively, when $t=2$; we resolve this question completely for $t=3$ and partially for $t\ge 4$. As an example, Gray and Johnson considered a sequence of graphs like $\mathbb{Z}^{d/2}$, which led them to ask for which $r$ and $m$ there is an independent $r$-cover of $\mathbb{Z}^m$. With sporadic examples from code theory and a Laurent polynomial technique, we argue that this question is intractable.
\end{abstract}

\pagenumbering{arabic}
\setlength{\baselineskip}{18pt}
\newpage
\section{Introduction}

Suppose that in a social network, every person has $d$ friends. The people in the network are divided into two equal parts, $R$ and $B$, which stands for Red and Blue. A uniformly random person has an idea, which is subsequently communicated to a uniformly random friend. Let $P_t(B)$ be the chance that the idea only reaches people in $B$ after $t$ messages, under the condition that it started in $B$, and similarly for $R$. Let $P_t(R,B)=(P_t(R),P_t(B))$ \cite{GrJ}.

Clearly, $1-P_1(B)$ is the number of friendships between $R$ and $B$, over $|B|$. Provided $|R|=|B|$, it is a given that $P_1(B)=P_1(R)$, which we call $\alpha$. Gray and Johnson showed that $P_2(R,B)$ falls in the convex hull of the points $(x,x^2)$ and $(x^2,x)$, where $x=0,\frac1d,\frac2d,\ldots,1$. They also asked whether an analogous result holds for $t>2$ \cite{GrJ}. Using the Mulholland-Smith inequality from evolutionary genetics \cite{MuS}, we prove that $P_t(B)\ge \alpha^t$ for all $t\ge 2$. Specially for $t=3$, with chemical graph theory \cite{GuT}, we show that the range of $P_3(R,B)$ is the set of rational convex combinations of $\left(\frac{l}{d},\frac{l^3}{d^3}\right)$, $0\le l\le d$, $\left(\frac{2l(l+1)}{(2l+1)d},\frac{2l^2(l+1)^2}{(2l+1)d^3}\right)$, $0<l<d$, and the reflections of these across the line $x=y$.

A related question about $P_2(R,B)$ concerns the plot of its possible values when the graph of the social network is $\mathbb{Z}^m$ modulo $N$, where $d=2m$. Question 11 of Gray and Johnson \cite{GrJ} reads, "For which $r,m$ does an independent exact $r$-cover of $\mathbb{Z}^m$ exist?" In the grid $\mathbb{Z}^m$, integer $m$-tuples are joined by an edge if one of their components differs by one and the rest are the same. The question concerns a subset of $\mathbb{Z}^m$ such that each element is joined to $2m$ non-elements and each non-element is joined to $r$ elements. Using their method, we prove that an independent exact $r$-cover of $\mathbb{Z}^m$ exists when $r|2m$, and using coding theory \cite{KKM}, when
$$(r,m)\in\{(4,25),(5,11),(6,13),(6,29),(6,61),(10,59)\},$$
but not when $\frac{2m+r}{\gcd(2m,r)}$ has a prime divisor larger than $\frac{2m+r}{r}$, such as in the case $\frac m2<r<m$, $m-r\notin 3\mathbb{Z}$, and $\frac{2m+r}{\gcd(m,r)}$ is not a power of $2$.

\section{Reining in $P_t(B,R)$ with entropy}

\medskip
\begin{theorem}\label{sidorenko}
If $P_1(B)=\alpha$, then $\alpha^t\le P_t(B)\le \alpha$.
\end{theorem}

\begin{proof}
Let $W_0,W_1,\ldots,W_t$ be a random walk with $W_0$ sampled uniformly at random from $B$ and $W_{i+1}$ a uniformly random neighbour of $W_i$ in $G$. Since $P_1(B)$ is the probability that $W_0,W_1\in B$ and $P_t(B)$ is the probability that $W_0,W_1,\ldots,W_t\in B$, it is immediately clear that $P_t(B)\le P_1(B)$.

The lower bound is a simple consequence of the Mulholland-Smith inequality \cite{MuS} from evolutionary genetics. For completeness, we give a proof using conditional entropy, attributed to Szegedy \cite{Gow}.

Let $X$ be a random variable with a finite set of values $X(\Omega)$, and for all $x\in X(\Omega)$, let $p_x=\mathbb{P}(X=x)$. Then an equivalent definition for the {\it entropy} of $X$ is
$$\mathbb{H}[X]=\sum_{x\in X(\Omega),p_x\neq 0}p_x\log_2\frac1{p_x}.$$
For example, if $X$ is the outcome of $n$ fair coin tosses, then $\mathbb{H}[X]=n$.

Given $X(\Omega)$, $\mathbb{H}[X]$ is maximal precisely when $X$ is a uniform random variable. From this, it follows that for every function $f$ defined on $X(\Omega)$, there exists a unique {\it conditionally independent} random variable $X'\sim X$ (up to the probability distribution of $(X,X')$) for which $f(X)=f(X')$ and $\mathbb{H}[(X,X')]$ is maximal.

Defining the {\it conditional entropy} as 
$$\mathbb{H}[Y|X]=\mathbb{E}_{x\in X(\Omega),p_x\neq 0}\mathbb{H}[Y|X=x],$$
one readily sees that $\mathbb{H}[Y|X]=\mathbb{H}[(Y,X)]-\mathbb{H}[X]$ and that if $X'$ is conditionally independent from $X$ with $f(X')=f(X)$, then $\mathbb{H}[g(X')|X]=\mathbb{H}[g(X')|f(X)]$.

Returning to the proof, let $(X_0,X_1,\ldots,X_t)$ be a random variable such that first, $(X_0,X_1)$ is a uniformly random edge of $G[B]$ and for $1\le i<t$, $X_{i+1}=X_{i-1}'$, where $(X'_0,X'_1,\ldots,X'_i)$ and $(X_0,X_1,\ldots,X_i)$ are conditionally independent with condition $X_i=X_i'$. By conditional independence, $(X_i,X_{i+1})\sim (X_i,X_{i-1})$, so consecutive pairs are uniformly random edges. By the properties of entropy,
\begin{align*}
\mathbb{H}[(X_0,\ldots,X_t)]&=\mathbb{H}[X_0]+\sum_{i=0}^{t-1}\mathbb{H}[X_{i+1}|(X_0,\ldots,X_i)] \\
&=\mathbb{H}[X_0]+\sum_{i=0}^{t-1}\mathbb{H}[X_{i+1}|X_i] \\
&=\sum_{i=0}^{t-1}\mathbb{H}[(X_i,X_{i+1})]-\sum_{i=1}^{t-1}\mathbb{H}[X_i].
\end{align*}
Since maximal entropy is attained by a uniform random variable, we deduce that
$$(t-1)\log n+\log p_t\ge t\log (\alpha d n),$$
where there are $n$ vertices in $B$, $p_t$ paths of length $t$, and the average degree of $G[B]$ is $\alpha d$. Thus, $p_t\ge n\alpha^t d^t$, so $P_t(B)=\frac{p_t}{nd^t}\ge \alpha^t$.
\end{proof}

\section{Exactly bounding the Zagreb index}

After proving Theorem \ref{sidorenko} when $t=2$, Gray and Johnson noted that if $d$ is fixed, an expression for $P_2(B)$ in terms of the vertex degrees of $G[B]$ allows for a tighter lower bound that takes into account how the degree values are integers. In chemical graph theory, this expression, the sum of square degrees, is known as the first Zagreb index \cite{GuT}. The second Zagreb index is connected to $P_3(B)$.

\medskip
\begin{lemma}\label{zagreb}
    Let $G=(V,E)$ be a graph with $n$ vertices and average degree $\alpha d\notin \mathbb{Z}$, where $0\le \alpha \le 1$. The second Zagreb index of $G$ is
    $$\zeta_2(G)=\sum_{v,w\in V}d_vd_w1_{vw\in E}$$
    where $d_v$ is the degree of vertex $v$. If $l=\lfloor \alpha d\rfloor$, then $\frac{\zeta_2(G)}{n}+l(l+1)(2l+1)$ is bounded below by the piecewise linear or quadratic expression
    $$(3l^2+3l+1)\alpha d -\min\{l(l+1-\alpha d),(l+1)(\alpha d-l),(l+1-\alpha d)(\alpha d-l)n\}.$$
\end{lemma}

\begin{proof}
    First, we show that $\zeta_2(G)$ is minimal when the degree values are $\lfloor \alpha d\rfloor$ or $\lceil \alpha d\rceil$. To this end, it suffices to show there is a minimiser $G$ in which the maximum degree $\Delta$ differs from the minimum degree $\delta$ by at most $1$.

    Suppose $d_v=\delta$ and $d_w=\Delta$. As $w$ has more neighbours, there must be a vertex $u$ that is adjacent to $w$ but not to $v$. Exclude $uw$ from $E$ and include $uv$. This decreases $d_w$ by $1$, so decreases $\frac12\zeta_2(G)$ by $\sum_{x\in V}d_x1_{xw\in E}$, and it also increases $d_v$ by $1$, so increases $\frac12\zeta_2(G)$ by $-1_{vw\in E}+\sum_{x\in V}d_x1_{xv\in E}$. Also, it changes $E$ to $E\setminus uw\cup uv$, contributing $-d_u(d_w-1)+d_u(d_v+1)$. Notice that
    $$\sum_{x\in V}d_x1_{xw\in E}\ge \Delta \delta \ge \sum_{x\in V}d_x1_{xv\in E},$$
    so $\frac12\zeta_2(G)$ decreases by at least $1_{vw\in E}+d_u(\Delta-\delta-2)\ge 0$. Such a step decreases the maximum degree of $G$ or else decreases the number of vertices with degree $\Delta$, so in at most $(\Delta-\alpha d)n$ steps, without increasing $\frac12\zeta_2(G)$, we reach a graph $G$ with $\Delta-\delta\le 1$.

    If $l\le \alpha d<l+1$, this means $n(l+1-\alpha d)$ vertices are degree $l$ and $n(\alpha d-l)$ vertices are degree $l+1$ \cite{GrJ}. Let $e_{00}$, $e_{01}$, and $e_{11}$ be the number of edges in $E$ that join two degree $l$ vertices, a degree $l$ vertex and a degree $l+1$ vertex, and two degree $l+1$ vertices, respectively. Then
    $$\frac12\zeta_2(G)=e_{00}l^2+e_{01}l(l+1)+e_{11}(l+1)^2.$$
    By double-counting edge endpoints with degree $l$ or with degree $l+1$, 
    \begin{align*}
        2e_{00}+e_{01}&=l\cdot n(l+1-\alpha d), \\
        2e_{11}+e_{01}&=(l+1)\cdot n(\alpha d-l).
    \end{align*}
    Eliminating $e_{00}$ and $e_{11}$ yields  
    $$\zeta_2(G)=l^3n(l+1-\alpha d)+(l+1)^3n(\alpha d-l)-e_{01},$$
    where it is easy to see that
    $$e_{01}\le \min\{l(l+1-\alpha d)n,(l+1)(\alpha d-l)n,(l+1-\alpha d)(\alpha d-l)n^2\}.$$
    This bound on $e_{01}$ is clear from combining $e_{00},e_{11}\ge 0$ in the above with an upper bound of $e_{01}$ by the number of pairs of vertices with degree $l$ and degree $l+1$.
\end{proof}

We leave it as an exercise to show that this lower bound is in fact sharp. It is non-smooth precisely at $\alpha d\in\left\{\frac{2l(l+1)}{2l+1},(l+1)(1-\frac1n),l(1+\frac1n)\right\}$. As $\alpha d$ grows from $l$ to $l+1$, of the three expressions in the minimum, the least one is:
\begin{itemize}
    \item the first up to $\frac{2l(l+1)}{2l+1}$, then the second, if $0\le l<\frac n2$;
    \item the first up to $(l+1)(1-\frac1n)$, then the third up to $l(1+\frac1n)$, and the second thereafter, if $\frac n2\le l<n-1$.
\end{itemize}
In particular, up to density $\frac12$, the lower bound for $\zeta_2(G)$ is piecewise linear.

\medskip
\begin{corollary}
    Given $P_3(B)\le P_3(R)$, the range of $P_3(R,B)$ is the set of rational convex combinations of $\left(\frac{l}{d},\frac{l^3}{d^3}\right)$, $0\le l\le d$, and $\left(\frac{2l(l+1)}{(2l+1)d},\frac{2l^2(l+1)^2}{(2l+1)d^3}\right)$, $0<l<d$. 
\end{corollary}

\begin{proof}
    Since $\zeta_2(G)$ counts the number of paths $w_0w_1w_2w_3$ in $G$ according to $w_1,w_2\in V(G)$, $P_3(B)=\frac{\zeta_2(G[B])}{|B|}d^{-3}$. Thus, dividing the lower bound of $\frac{\zeta_2(G)}{n^3}$ in Lemma \ref{zagreb} (for sufficiently large $n$) by $d^3$ yields $P_3(B)\ge L(\alpha)$, where $L$ is a piecewise linear function that breaks at $\frac{l}{d}$ and $\frac{2l(l+1)}{(2l+1)d}$ with respective values $l^3d^{-3}$ and $\frac{2l^2(l+1)^2}{2l+1}d^{-3}$. On the other hand, in Theorem \ref{sidorenko}, we saw that $P_3(R)\le P_1(R)=\alpha$. Since $L$ is increasing, this proves that if $P_3(R,B)=(x,y)$, then $y\ge L(x)$.

    For the converse, it suffices to show that the extreme points of the convex hull can be attained by some $G$ with equal partition $B\cup R$. The main reason is that by taking $n_1$, $n_2$ and $n_3$ disjoint copies of some three extreme points, the value of $P_t(R,B)$ in the resulting graph is the point in their triangle with barycentric coordinates $[n_1:n_2:n_3]$. Every rational point within the convex polygonal region can be written in this form, by taking a triangulation.

    For $(0,0)$, use the two parts of a complete bipartite graph with part sizes $d$ and $d$. For $\left(\frac ld,\frac {l^3}{d^3}\right)$ with $0<l\le d$, just draw a bipartite graph with part sizes $d^2l$ and $d^2l$ as $G[B]$, where the degree of each vertex is $l$. Thus, $P_3(B)=\frac{l^3}{d^3}$. Let $G[R]$ contain $2d(d-l)l$ isolated vertices, each joined in $G$ to $d$ vertices in $B$, with $d-l$ joined to each vertex in $B$, while the remaining $2dl^2$ vertices in $G[R]$ form a $d$-regular graph, so that $P_3(R)=P_1(R)=\frac{l}{d}$.

    For $\left(\frac{2l(l+1)}{(2l+1)d},\frac{2l^2(l+1)^2}{(2l+1)d^3}\right)$ with $0<l<d$, let $G[B]$ be a bipartite graph with part sizes $d^2l$ and $d^2(l+1)$, where the degree of every vertex in either part is $l+1$ or $l$, respectively. Thus, $P_3(B)=\frac{2l^2(l+1)^2}{(2l+1)d^3}$. Let $G[R]$ contain $d(2dl-2l^2-2l+d)$ isolated vertices and a $d$-regular graph on $2dl(l+1)$ vertices, so that like before, $P_3(R)=\frac{2l(l+1)}{(2l+1)d}$. We draw edges between $G|B]$ and $G[R]$ to make $G$ $d$-regular.

    Therefore, all extreme points of the convex hull, and in fact all rational points it contains, are possible values of $P_3(R,B)$.
\end{proof}

Using the very example we gave for $\left(\frac ld,\frac{l^3}{d^3}\right)$, we can see that as $d$ varies, $(q,q^t)$ is a possible value of $P_t(R,B)$ for all $q\in\mathbb{Q}\cap (0,1)$. Hence, Theorem \ref{sidorenko} characterises $P_t(R,B)$ as $d$ varies. But if $d$ is fixed, it is not known whether the piecewise linearity phenomenon for $t=2$ \cite{GrJ} and now $t=3$ holds for longer random walks.

\section{Independent exact $r$-covers of $\mathbb{Z}^m$}

In their Theorem 6, Gray and Johnson observed that if there is an independent exact $r$-cover for $\mathbb{Z}^m$, then there is an independent exact $kr$-cover for $\mathbb{Z}^{km}$ \cite{GrJ}. The general version of their linear constructions is as follows.

\medskip
\begin{theorem}
    If $r$ divides $2m$, then there is an independent exact $r$-cover of $\mathbb{Z}^m$.
\end{theorem}

\begin{proof}
    Let $a_1,a_2,\ldots,a_m$ be integers and $q$ be a positive integer. The set
    $$\{(x_1,\ldots,x_m)\in \mathbb{Z}^m|a_1x_1+\ldots+a_mx_m\equiv 0\pmod q\}$$
    is independent precisely when the $a_i$ are nonzero modulo $q$ and is an exact $r$-cover precisely when the $2m$ numbers $\pm a_i$ take on every nonzero residue modulo $q$ exactly $r$ times. This is possible if and only if $r(q-1)=2m$, so $q=\frac{2m}r+1$. Indeed, if $r$ is even, we can let $a_i$ be a list each nonzero residue $\frac12r$ times, or else $q$ is odd, so we can let the $a_i$ list each of $1,2,\ldots,\frac{q-1}{2}$ exactly $r$ times.
\end{proof}

In their Theorem 5, Gray and Johnson observed that if an independent exact $r$-cover of $\mathbb{Z}^m$ exists, then $(1-\frac{r}{2m},(1-\frac{r}{2m})^2)$ is a limit point of possible values of $P_2(R,B)$ for $m$-dimensional torus graphs. In reverse, it is obvious that if there is an independent exact $r$-cover of the torus $[N]^m$, then its preimage in $\mathbb{Z}^m$ (under the quotient map given componentwise by $\mathbb{Z}\mapsto \mathbb{Z}/N\mathbb{Z}$) is an independent exact $r$-cover of $\mathbb{Z}^m$ if $N\ge 3$ and an independent exact $2r$-cover if $N=2$.

In coding theory, and independent exact $r$-cover of $[2]^m$ or $[3]^m$ is known as a completely regular $\{m;r\}$-code and $\{2m;r\}$-code, respectively. Independence corresponds to all $m$ or $2m$ neighbours being not in the set, while the exact $r$-cover property corresponds to non-elements being adjacent to exactly $r$ elements. There are known to exist $\{m;r\}$-codes in $[2]^m$ for 
$$(m,r)=(13,3),(29,3),(59,5),(61,3)$$ 
and $\{2m;r\}$-codes in $[3]^m$ for $(m,r)=(11,5),(25,4)$ \cite{KKM}. Hence, it is abundantly possible for there to be an independent $r$-cover of $\mathbb{Z}^m$ when $r$ does not divide $2m$.

Yet $0<r\le m$ is not sufficient for there to be an independent $r$-cover of $\mathbb{Z}^m$.

\medskip
\begin{theorem}
    If there is an independent $r$-cover of $\mathbb{Z}^m$, then for every prime $p$ that divides $\frac{2m+r}{\gcd(2m,r)}$, we have $p\le \frac{2m}{r}+1$.
\end{theorem}

\begin{proof}
    For every function $f:\mathbb{Z}^m\to \mathbb{C}$, let $\xi_i\cdot f$ be defined by 
    $$(\xi_i\cdot f)(x)=f(x+e_i),$$ 
    where $e_i$ is the $i$-th unit vector. This extends to a unique ring action $\cdot$ of the Laurent polynomial ring $\mathcal{L}=\mathbb{C}[\xi_1,\ldots,\xi_m,\xi_1^{-1},\ldots,\xi_m^{-1}]$ upon the additive group of functions $f:\mathbb{Z}^m\to \mathbb{C}$. We study the action of $\varphi\in \mathcal{L}$ given by
    $$\varphi(\xi_1,\ldots,\xi_m)=r+\sum_{i=1}^m (\xi_i+\xi_i^{-1}).$$
    This action maps $f:\mathbb{Z}^m\to\{0,1\}$ to a constant function equal to $r$ if (and only if) $f$ is the indicator function of an independent $r$-cover of $\mathbb{Z}^m$. It also maps the constant $1$ to the constant $r+2m$. Hence, it annihilates the integer-valued 
    $$g=\frac{2m+r}{\text{gcd}(2m,r)} f-\frac{r}{\text{gcd}(2m,r)}.$$

     Let $\varphi_k=\varphi(\xi_1^k,\ldots,\xi_m^k)$. Then by the freshman's dream, the integer coefficients of $\varphi_{kp}$ and $\varphi_k^p$ are equal modulo $p$. From $\varphi_k\cdot g=0$, we can deduce that $\varphi_{pk}\cdot g$ vanishes modulo $p$. Since its coefficients are at most $r(2m+r)$, this implies $\varphi_{pk}\cdot g=0$, provided $p>r(2m+r)$. So $\varphi_k\cdot g=0$ if the prime factors of $k$ exceed $r(2m+r)$. Let $K$ be the product of all primes $p\le r(2m+r)$. Then 
     $$\varphi_{1+sK}\cdot g=0\qquad (s=0,1,\ldots).$$

     Let $\mathcal{I}\le \mathcal{L}$ be the intersection of the $\mathcal{L}$-ideals containing $\{\varphi_{1+sK}|s=0,1,\ldots\}$. By Hilbert's Nullstellensatz \cite{Hil}, if $\theta\in \mathcal{L}$ vanishes at every common zero $z\in\mathbb{C}^m$ of the $\varphi_{1+sK}$, then a power of $\theta$ is in $\mathcal{I}$. Such a common zero satisfies
     $$r1^s+\sum_{i=1}^m z_i(z_i^K)^s+\sum_{i=1}^m z_i^{-1}(z_i^{-K})^s=0.$$
     Grouping these terms by the distinct values among $1,z_i^K,z_i^{-K}$ and inverting their Vandermonde matrix to solve for their coefficients yields, in particular, that
     $$r+\sum_{\{i:1\le i\le m,z_i^K=1\}} (z_i+z_i^{-1})=0.$$

     Let $p$ be a prime divisor of $K$. If $z_i^p=1$ whenever $z_i^K=1$, this is a sum of at most $r+2m$ terms, each of which are $p$-th roots of unity. Not all terms are $1$, for the sum is less than $r$. Since it is well-known that the minimal polynomial of the primitive $p$-th root of unity is $\xi^{p-1}+\ldots+\xi+1$, this means all $p$-th roots of unity must be featured in equally many terms, whence $pr\le r+2m$.

     Therefore, assuming $p>\frac{2m}{r}+1$, we can be certain that the polynomial
     $$\theta(\xi_1,\ldots,\xi_m)=\prod_{i=1}^m \left(1+\xi_i^p+\ldots+\xi_i^{p(K/p-1)}\right)$$
     vanishes at $z$, because there is an $i$ for which $z_i^K=1$ and $z_i^p\neq 1$, so $\frac{z_i^K-1}{z_i^p-1}=0$. By the Nullstellensatz, $\theta^k\in \mathcal{L}$ for some positive integer $k$, so $\theta^k\cdot g=0$. If $p$ divides $\frac{2m+r}{\gcd(2m,r)}$, then modulo $p$, $g$ is a constant coprime to $p$. The action of $\theta^k$ on a constant is to multiply by the sum of its coefficients, $\theta^k(1,\ldots,1)=(K/p)^{mk}$, which is also coprime to $p$. We arrived at a contradiction!

     Contrapositively, if $p$ divides $\frac{2m+r}{\gcd(2m,r)}$ then $p\le \frac{2m}{r}+1$.
\end{proof}

In particular, if $\frac m2<r<m$, so $\frac{2m}{r}+1<5$, the only prime divisors of $\frac{2m+r}{\gcd(2m,r)}$ can be $2$ or $3$, and if $m-r\notin 3\mathbb{Z}$, this means $\frac{2m+r}{\gcd(m,r)}$ is a power of $2$.

Since Gray and Johnson showed that an independent $r$-cover of $\mathbb{Z}^m$ does not exist when $m<r<2m$, this completely answers their Question 11 \cite{GrJ} when $m\le 12$, except for $(m,r)=(7,4),(10,7),(11,3),(11,10)$.

\section{Conclusion}

As we have seen, this applicable graph theory topic relates to coding theory and even algebraic number theory. Further to this, we believe that evaluating the range of $P_t(R,B)$ for planar triangulations may be of geographical interest. Moreover, let us not forget the question of $\mathcal{P}(\mathcal{T}^m)$ \cite{GrJ}, for which we enquire:

\medskip
\begin{question}
    Is the following true?
    $$\mathcal{P}(\mathcal{T}^m)=\text{SymConv}\left\langle\left(1-\frac{r}{2m},(1-\frac{r}{2m})^2\right)|\exists \text{ an independent }r\text{-cover of }\mathbb{Z}^m\right\rangle$$
\end{question}

\section{Declaration}

The self-funded author did not refrain from making use of the search and creation functions of LLM infrastructure, but communicated and proofread without.

\textsc{Independent author in Szeged, Hungary.} \\ \\
\textit{E-mail address:} \texttt{kkw25@cantab.ac.uk}


\begin{thebibliography}{1}

\bibitem{MuS}
    Mulholland, H. P., Smith, C. A. B. {\it An Inequality Arising in Genetical Theory.} American Mathematical Monthly {\bf 66} (8), 673–683, 1959. \url{doi.org/10.2307/2309342}

\bibitem{Gow}
    Gowers, W. T. {\it Using entropy to count paths of length $3$.} Topics in Combinatorics (Cambridge Part III course), @TimothyGowers0 on YouTube, 2020. \url{https://youtu.be/YGiXG575fNI?si=z6c8bB7e8G-LxbhM} 

\bibitem{GrJ}
    Gray, R., Johnson, J. R. {\it Asymmetry of 2-step transit probabilities in 2-coloured regular graphs.} Discrete Mathematics {\bf 348} (12), Article 114645, 2025.

\bibitem{Hil}
    Hilbert, D. {\it Über die vollen Invariantensysteme.}  Mathematische Annalen {\bf 42} (3), 313–373, 1893. \url{doi.org/10.1007/BF01444162}

\bibitem{GuT}
    Gutman, I., Trinajstić, N. {\it Graph Theory and Molecular Orbitals, Total $\pi$-Electron Energy of Alternant Hydrocarbons.} Chemical Physics Letters {\bf 17} (4), 535–538, 1972. \url{doi.org/10.1016/0009-2614(72)85099-1}

\bibitem{KKM}
    Koolen, J. H., Krotov, D. S., Martin, W. J. {\it Completely regular codes: tables of small parameters for binary and ternary Hamming graphs.} In Shi, M., Solé, P. (eds.), {\it Completely Regular Codes in Distance Regular Graphs.} Chapman and Hall, CRC Press, Abingdon-on-Thames, UK, 2025. \url{doi.org/10.1201/9781003393931}

\end{thebibliography}
\end{document}